\documentclass[11pt,reqno,oneside]{amsart}
\usepackage{amsmath,amssymb,amsthm}
\usepackage{iftex}
\ifPDFTeX
  \usepackage[T1]{fontenc}
  \usepackage{lmodern}
\fi
\usepackage[expansion=false]{microtype}
\usepackage[hidelinks,bookmarksnumbered,pdftitle={Weak type (1,1) estimates for higher order Christ-Journe commutators}]{hyperref}
\newtheorem{theorem}{Theorem}[section]
\newtheorem{lemma}[theorem]{Lemma}
\newcommand{\R}{\mathbb R}
\newcommand{\Z}{\mathbb Z}
\DeclareMathOperator{\supp}{supp}
\numberwithin{equation}{section}
\allowdisplaybreaks[2]
\begin{document}
\title[Higher order Christ-Journ\'e commutators]{Weak type $(1,1)$ estimates for higher order Christ-Journ\'e commutators}
\date{}

\author[]{Xudong Lai}
\address{Xudong Lai:
Institute for Advanced Study in Mathematics\\
Harbin Institute of Technology\\
Harbin
150001\\
China;
Zhengzhou Advanced Research Institute\\
Harbin Institute of Technology\\
Zhengzhou
450000\\
China}

\email{xudonglai@hit.edu.cn\ xudonglai@mail.bnu.edu.cn}
\thanks{This work is supported by National Natural Science Foundation of China (No. 12322107, No. 12271124 and No. W2441002) and Heilongjiang Provincial Natural Science Foundation of China (No. YQ2022A005).}
%\date{\today}
%\subjclass[2010]{Primary  42B20; Secondary 42B25}

%\date{\today}

\begin{abstract}
We prove that the $l$th-order Christ-Journ\'e commutator associated with a standard Calder\'on-Zygmund convolution kernel is of weak type $(1,1)$ in every dimension $d\geq2$ for every $l\geq1$ and all $a_1,\ldots,a_l\in L^\infty(\R^d)$. This resolves a problem raised by Christ and Journ\'e in 1987.
\end{abstract}
\maketitle

\section{Introduction}\label{sec:intro}

Let $\mathrm{A}$ be a Lipschitz function on the real line. The Calder\'on commutator introduced by A. P. Calder\'on \cite{Cal} has the principal value formula
\[
 C[\mathrm{A}]f(x)={\rm{p.v.}}
     \int_{\R}K(x-y)
      \frac{\mathrm{A}(x)-\mathrm{A}(y)}{x-y}\,f(y)\,dy,
\]
up to a normalization constant. The difference quotient in this formula is determined by an average along the interval joining $y$ to $x$. Indeed, for $x\ne y$,
\[
 \frac{\mathrm{A}(x)-\mathrm{A}(y)}{x-y}
   =\int_0^1 \mathrm{A}'\bigl(y+t(x-y)\bigr)\,dt.
\]
In higher dimensions we can replace $\mathrm{A}'$ by $a\in L^\infty(\R^d)$ and set
\begin{equation}\label{eq:segment}
 m_{x,y}a=\int_0^1 a\bigl(y+t(x-y)\bigr)\,dt.
\end{equation}
Christ and Journ\'e \cite{CJ} studied the operators of this type obtained by multiplying a convolution kernel by a product of these segment averages.

More precisely, let $K$ be a tempered distribution on $\R^d$ represented by a locally bounded function off the origin. Assume that for some $A<\infty$ and $0<\varepsilon\leq1$,
\begin{subequations}\label{eq:kernel}
\begin{align}
 |K(z)|&\leq A|z|^{-d} &&(z\ne0),\label{eq:size}\\
 |K(z+v)-K(z)|&\leq A|v|^\varepsilon|z|^{-d-\varepsilon}
       &&(0<2|v|\leq|z|),\label{eq:holder}\\
 \|\widehat K\|_\infty&\leq A.\label{eq:fourier}
\end{align}
\end{subequations}
For a positive integer $l$ and functions $a_1,\ldots,a_l\in L^\infty(\R^d)$, let $T[a_1,\ldots,a_l]$ be the $l$th-order Christ-Journ\'e commutator associated with $K$. If $f\in L^2(\R^d)$ has compact support, then for almost every $x$ outside its support,
\begin{equation}\label{eq:operator}
 T[a_1,\ldots,a_l]f(x)=\int_{\R^d}K(x-y)
      \left(\prod_{i=1}^l m_{x,y}a_i\right) f(y)\,dy .
\end{equation}
On $L^2$ space, we use the multilinear form $\Lambda_{\mathrm{CJ},K}$ of Christ and Journ\'e \cite[\S5]{CJ}, in the formulation of \cite[Example~2.2 and Theorem~2.8(ii)]{SSS}. Thus for $f,g\in L^2(\R^d)$, 
\[
 \langle T[a_1,\ldots,a_l] f,g\rangle
    =\Lambda_{\mathrm{CJ},K}(a_1,\ldots,a_l,f,\overline g).
\]
Here $\langle u,g\rangle=\int_{\R^d} u(x)\overline{g(x)}\,dx$.
This form determines $T[a_1,\ldots,a_l]$ on $L^2(\R^d)$ by duality and
yields the integral representation \eqref{eq:operator} away from the support
of $f$.

Christ and Journ\'e proved strong $L^p$ bounds of $T[a_1,\ldots,a_l]$ for $1<p<\infty$ and asked a problem whether a weak $(1,1)$ estimate holds \cite[p.~79]{CJ}. Grafakos and Honz\'{\i}k \cite{GH} proved the first-order estimate in the plane under a first derivative bound and annular cancellation for $K$. Seeger \cite{Seeger} then proved it for all $d\geq2$ under \eqref{eq:kernel}. The higher-order problem remained open and was highlighted explicitly  by Seeger, Smart and Street \cite[\S1.2(viii)]{SSS}: Does weak type $(1,1)$ of $T[a_1,\ldots,a_l]$ hold for $l\geq2$ when each $a_i$ is merely bounded? For some related work, we refer to see \cite{BKS,DL15,DL18a,DL18b,DL}

In this paper, we resolve this problem. Our main theorem is stated as follows. 

\begin{theorem}\label{thm:main}
Let $d\geq2$, $l\geq1$, and suppose that $K$ satisfies \eqref{eq:kernel}. For $a_1,\ldots,a_l\in L^\infty(\R^d)$, the operator $T[a_1,\ldots,a_l]$ extends uniquely from $L^1\cap L^2$ to a bounded linear map from $L^1$ to weak $L^1$. That is, there exists a constant $C_{d,l,\varepsilon}$ such that for every $f\in L^1(\R^d)$ and $\lambda>0$,
\begin{equation}\label{eq:main}
 \lambda\big|\{x:|T[a_1,\ldots,a_l]f(x)|>\lambda\}\big|
 \leq C_{d,l,\varepsilon}\,A
     \left(\prod_{i=1}^l\|a_i\|_\infty\right)\|f\|_1 .
\end{equation}
\end{theorem}

Since $a_i\in L^\infty(\R^d)$, $m_{x,y}a_i$ is a rough kernel. The first-order Christ--Journ\'e commutator is closely related to rough
singular integrals. Indeed, the arguments of Grafakos--Honz\'ik
\cite{GH} and Seeger \cite{Seeger} draw on techniques developed for
such operators in \cite{ChristRough,ChristRubio,DLcriterion,Hofmann,SeegerRough}.  
%Let $\Omega$ be a homogeneous function and have mean zero on the unit sphere $S^{d-1}$. Consider the convolution kernel $|z|^{-d}\Omega(z/|z|)$. Christ \cite{ChristRough} developed the $TT^*$ methods to establish the weak $(1,1)$ bounds for rough operators, including maximal averaging operators with rough kernel $\Omega$. In the plane, Christ and Rubio de Francia \cite{ChristRubio} proved weak type $(1,1)$ bound of the singular integral operator with rough kernel $\Omega$ for $\Omega\in L\log L(S^1)$, and Hofmann \cite{Hofmann} obtained it independently for $\Omega\in L^q(S^1)$, $q>1$.  Seeger \cite{SeegerRough} proved weak type $(1,1)$ bound of the singular integral operator with rough kernel in all dimensions $d\geq2$ by a microlocal decomposition, and Tao \cite{TaoRough} extended this result to homogeneous convolution operators on homogeneous groups. We refer to see a weak-$(1,1)$ boundedness criterion for rough singular integral operators in \cite{DLcriterion}. 
It should be pointed out that all these mentioned results \cite{ChristRough,ChristRubio,DLcriterion,SeegerRough,TaoRough}  involve a single rough factor, as does
the first-order Christ--Journ\'e commutator. The arguments in
\cite{GH,Seeger} exploit this structure and do not extend directly to
higher-order Christ--Journ\'e commutators, whose kernels contain products of several
independent segment averages. In this paper, we develop new arguments
to address the difficulties arising from these multiple rough factors.

We now outline the main ideas of the proof. We apply the Calder\'on-Zygmund decomposition to reduce the problem to estimating the bad functions $b_Q$ supported on dyadic cubes $Q$. Write $2^{L(Q)}$ for the side length of $Q$ and put $n=j-L(Q)$ when the kernel is restricted to distances comparable to $2^j$. For large $n$ the contribution from $Q$ is supported in a dilate of side length comparable to $2^j$. We decide whether $Q$ is sparse or dense by comparing the volume of this dilate with the mass of cubes no larger than $Q$ whose dilates meet it. For the sparse part we expand the square of the sum and use the mass bound to control each intersection sum. This gives a summable $L^2$ estimate in $n$.

For the dense part we use the lower bound on the same mass to construct a covering with controlled total volume. We choose the representatives in decreasing order of side length and assign every dense cube to exactly one of them. All segments contributing to a given group lie in its covering cube $I$. Thus for that group and any $i$, we can use a single function $F=a_i\mathbf1_I$, where $\mathbf1_I$ is the indicator of $I$, and smooth it at a length $s_Q$ chosen separately for each $Q$. Lemma~\ref{lem:energy} estimates the part removed by smoothing. We make a microlocal decomposition and partition the segment directions into small spherical cells. For frequencies away from the hyperplane perpendicular to the segment direction, integration along the segment gives decay. For the remaining frequencies, a fixed frequency can contribute only for directions in a thin strip about its perpendicular equator. Combining this count with the spatial distribution of the cubes gives a weighted square estimate for the smoothing error. The above arguments work for multiple $m_{x,y}a_i$s and  we can apply the estimate to each $a_i$ in turn. 

\subsection*{Organization}
Section~\ref{sec:setup} reduces Theorem~\ref{thm:main} to three estimates for the bad functions and derives the weak type bound from them. Section~\ref{sec:ann} proves the estimate for small $n$ and gives a translation bound for the dyadic kernels. Section~\ref{sec:geometry} proves the sparse estimate and constructs the dense groups. Section~\ref{sec:energy} proves the local square estimate, which we apply to the dense groups in Section~\ref{sec:dense}.

\subsection*{Notation}
For nonnegative quantities $A$ and $B$, we write $A\lesssim B$ if $A\leq CB$ for a constant $C$ depending only on the dimension and the fixed cutoffs. Subscripts indicate additional dependence. We write $A\simeq B$ when $A\lesssim B$ and $B\lesssim A$. For a measurable set $E$, let $\mathbf1_E$ be its indicator and $|E|$ its measure, with Lebesgue measure in $\R^d$ and surface measure on spheres. We write $\|\cdot\|_p$ for the $L^p(\R^d)$ norm, $|x|$ for the Euclidean norm, and $\langle x,\xi\rangle$ for the Euclidean inner product. Our Fourier transform and inverse transform are
\[
 \widehat f(\xi)=\mathcal F f(\xi)=\int_{\R^d} f(y)e^{-i\langle y,\xi\rangle}\,dy,
 \qquad g^\vee(x)=\mathcal F^{-1}g(x)=(2\pi)^{-d}\int_{\R^d}g(\xi)e^{i\langle x,\xi\rangle}\,d\xi .
\]
Cubes have sides parallel to the coordinate axes unless specified otherwise. The center and side length of $Q$ are $y_Q$ and $\ell(Q)$, and if $Q$ is dyadic we write $\ell(Q)=2^{L(Q)}$. For $c>0$, $cQ$ denotes the concentric dilate with side length $c\ell(Q)$. For support and intersection statements, cubes and their dilates are
taken to be closed.

\medskip

\section{Reduction to estimates for the bad functions}\label{sec:setup}
Fix $f\in L^1(\R^d)$ and $\lambda>0$. By homogeneity we may take
$A\leq1$ and $\|a_i\|_\infty\leq1$ for every $i$. We write $T=T[a_1,\ldots,a_l]$.

\subsection{The Calder\'on-Zygmund decomposition}
We use the dyadic Calder\'on-Zygmund decomposition at height $\lambda$
\cite[Chapter I]{Stein}. We collect the properties needed below.

\begin{lemma}\label{lem:cz}
Let $\mathcal Q$ be the family of maximal dyadic cubes $Q$ for which
$|Q|^{-1}\int_Q |f|>\lambda$. They have disjoint interiors. On each $Q$, set
$f_Q=|Q|^{-1}\int_Q f$, $b_Q=(f-f_Q)\mathbf1_Q$, and $g=f_Q$. Set $g=f$
outside the union of the cubes. Then we have the following properties.
\begin{align}
 f &=g+\sum_{Q\in\mathcal Q}b_Q, &
 \sum_{Q\in\mathcal Q}|Q|&\leq\lambda^{-1}\|f\|_1,\label{eq:cz1}\\
 \|g\|_1&\leq\|f\|_1, &
 \|g\|_\infty&\leq 2^d\lambda,\label{eq:cz2}\\
 \supp b_Q&\subset Q, &
 \int_Q b_Q&=0,\label{eq:cz3}\\
 m_Q:=\|b_Q\|_1&\leq 2\int_Q |f|\leq C_0\lambda |Q|, &
 \sum_{Q\in\mathcal Q}m_Q&\leq2\|f\|_1,\label{eq:cz4}
\end{align}
where $C_0=2^{d+1}$.
\end{lemma}

We first prove \eqref{eq:main} for compactly supported dyadic step functions.
Such an $f$ is constant on the cubes of one fixed dyadic side length and
vanishes on all but finitely many of them. If a maximal cube $Q$ meets one of
these nonzero cubes in positive measure, maximality forces $Q$ to contain
that cube. Every $Q\in\mathcal Q$ meets at least one such cube in positive
measure, so disjointness of the interiors implies that $\mathcal Q$ is finite.
Since $f=g+\sum_Q b_Q$, linearity gives
\[
 |\{x:|Tf(x)|>\lambda\}|
 \leq |\{x:|Tg(x)|>\lambda/2\}|
   +\Big|\Big\{x:\Big|T\Big(\sum_{Q\in\mathcal Q}b_Q\Big)(x)\Big|>\lambda/2\Big\}\Big|.
\]

\subsection{The good function}
The $L^2$ estimate of Christ and Journ\'e \cite[Theorem~3]{CJ} gives
$\|Tu\|_2\lesssim_{l,\varepsilon}\|u\|_2$. By Chebyshev's inequality,
this estimate, and \eqref{eq:cz2},
\begin{equation}\label{eq:good}
 |\{|Tg|>\lambda/2\}|\leq 4\lambda^{-2}\|Tg\|_2^2
 \lesssim_{l,\varepsilon}\lambda^{-2}\|g\|_\infty\|g\|_1
 \lesssim_{l,\varepsilon}\lambda^{-1}\|f\|_1.
\end{equation}
It remains to estimate the contribution of the bad functions. We use the
mass bound $m_Q\leq C_0\lambda|Q|$ to sum contributions from different
cubes, and the cancellation $\int_Q b_Q=0$ when estimating a single cube.

\subsection{Three estimates for the bad functions}
Choose a nonincreasing radial cutoff $\varphi\in C_c^\infty(\R^d)$ equal to one on
$|z|\leq1$ and zero on $|z|\geq6/5$. For $j\in\Z$ put
\[
 \varphi_j(z)=\varphi(2^{-j}z)-\varphi(2^{-j+1}z),\qquad K_j=\varphi_j K .
\]
For $z\ne0$ we have $\sum_j\varphi_j(z)=1$. Let $T_j$ be the operator
in \eqref{eq:operator} with $K_j$ in place of $K$, so that
\[
 (T_jb_Q)(x)=\int_Q K_j(x-y)
            \left(\prod_{i=1}^l m_{x,y}a_i\right)b_Q(y)\,dy .
\]
The integrand vanishes unless $2^{j-1}\leq |x-y|\leq(6/5)2^j$.
We use the integer $n=j-L(Q)$ so that the ratio of the kernel radius
$2^j$ to the side length $\ell(Q)=2^{L(Q)}$ is $2^n$.

For any finite family $\mathcal F\subset\mathcal Q$ write
$M_{\mathcal F}=\sum_{Q\in\mathcal F}m_Q$. At fixed $n$ set
\[
 j(Q,n)=L(Q)+n,\qquad R_Q=2^{j(Q,n)},\qquad D_Q=16\cdot 2^n Q .
\]
Write $|z|_\infty=\max_{1\leq k\leq d}|z_k|$ for $z=(z_1,\ldots,z_d)$.
If $n\geq0$, then $D_Q$ contains $Q$. For $y\in Q$ and
$K_{j(Q,n)}(x-y)\ne0$ we have
$|x-y_Q|_\infty\leq |x-y|+\ell(Q)/2\leq(6/5)R_Q+R_Q/2<8R_Q$.
Since $8R_Q$ is the half side length of $D_Q$, the support of
$T_{j(Q,n)}b_Q$ lies in $D_Q$. We use this containment in Section~\ref{sec:geometry}.

Set $E=\bigcup_{Q\in\mathcal Q}2^{10}Q$. By \eqref{eq:cz1},
$|E|\leq 2^{10d}\lambda^{-1}\|f\|_1$. If $x\notin E$ and $y\in Q$, then
\[
 |x-y|\geq |x-y_Q|_\infty-|y-y_Q|_\infty
 \geq\tfrac12(2^{10}-1)2^{L(Q)}.
\]
For $n<0$ this lower bound exceeds the upper bound $(6/5)2^{L(Q)+n}$
on the support of $K_{j(Q,n)}$. Thus only terms with $n\geq0$ contribute on the set $E^c=\R^d\setminus E$.

For large $n$, the local estimate will use an angular width $h_n$ and a
lower cutoff $t_n$ in the segment parameter. Fix a positive integer
$n_0=n_0(d)$ so large that for all $n\geq n_0$,
\begin{equation}\label{eq:scales}
 h_n=(1+n)^{-24}\leq 1/20,\qquad t_n=(1+n)^{-3},\qquad
 \sqrt d\,2^{-n}\leq h_n t_n .
\end{equation}
Such an $n_0$ exists since $2^{-n}$ decays faster than
$h_n t_n=(1+n)^{-27}$. For $0\leq n<n_0$ the size estimate for $K$
suffices, as we show in Section~\ref{sec:ann}.

\begin{lemma}[Small $n$]\label{lem:small}
For every finite $\mathcal F\subset\mathcal Q$,
\begin{equation}\label{eq:small}
 \sum_{0\leq n<n_0}\sum_{Q\in\mathcal F}\|T_{j(Q,n)}b_Q\|_1
 \lesssim M_{\mathcal F}.
\end{equation}
\end{lemma}

Now fix $n\geq n_0$ and put $\delta_n=(1+n)^{-4}$. We compare the mass near
$D_Q$ with its volume. We call $Q\in\mathcal F$ \emph{sparse for $n$} if
\begin{equation}\label{eq:sparse-def}
 \sum_{\substack{P\in\mathcal F:\,L(P)\leq L(Q)\\D_P\cap D_Q\ne\varnothing}}m_P
 \leq \delta_n\lambda |D_Q|.
\end{equation}
The sum includes $Q$ itself. We call $Q$ \emph{dense for $n$} when this sum
exceeds $\delta_n\lambda|D_Q|$. Write $\mathcal F_s(n)$ and $\mathcal F_d(n)$ for
the sparse and dense families, respectively.

\begin{lemma}[Sparse cubes]\label{lem:sparse}
For every $n\geq n_0$, we have
\begin{equation}\label{eq:sparse}
 \left\|\sum_{Q\in\mathcal F_s(n)}T_{j(Q,n)}b_Q\right\|_2
 \lesssim (1+n)^{-2}(\lambda M_{\mathcal F})^{1/2}.
\end{equation}
\end{lemma}

\begin{lemma}[Dense cubes]\label{lem:dense}
There are numbers $\gamma_{n,\varepsilon}\geq0$, depending only on $n,d,\varepsilon$, such that
\begin{equation}\label{eq:dense}
 \sum_{Q\in\mathcal F_d(n)}\|T_{j(Q,n)}b_Q\|_1
 \lesssim_l \gamma_{n,\varepsilon}M_{\mathcal F},
 \qquad \sum_{n\geq n_0}\gamma_{n,\varepsilon}<\infty .
\end{equation}
\end{lemma}

We prove Lemma~\ref{lem:sparse} in Section~\ref{sec:geometry} and
Lemma~\ref{lem:dense} in Section~\ref{sec:dense}.

\subsection{Completion of the weak type estimate}
Fix a finite family $\mathcal F\subset\mathcal Q$. We put the terms with
$0\leq n<n_0$ and the dense terms with $n\geq n_0$ into $X$, and put the
sparse terms with $n\geq n_0$ into $Y$.
\begin{align*}
 X&=\sum_{0\leq n<n_0}\sum_{Q\in\mathcal F}T_{j(Q,n)}b_Q
       +\sum_{n\geq n_0}\sum_{Q\in\mathcal F_d(n)}T_{j(Q,n)}b_Q,\\
 Y&=\sum_{n\geq n_0}\sum_{Q\in\mathcal F_s(n)}T_{j(Q,n)}b_Q .
\end{align*}
Lemmas~\ref{lem:small} and \ref{lem:dense} give absolute convergence in $L^1$
and $\|X\|_1\lesssim_{l,\varepsilon}M_{\mathcal F}$. By Lemma~\ref{lem:sparse},
\[
 \sum_{n\geq n_0}\left\|\sum_{Q\in\mathcal F_s(n)}T_{j(Q,n)}b_Q\right\|_2
 \lesssim (\lambda M_{\mathcal F})^{1/2}\sum_{n\geq n_0}(1+n)^{-2}
 \lesssim (\lambda M_{\mathcal F})^{1/2}.
\]
Thus $\|Y\|_2\lesssim(\lambda M_{\mathcal F})^{1/2}$. For fixed $x\in E^c$,
the distances from $x$ to the finite union of the cubes in $\mathcal F$
are bounded away from zero and bounded above. Only finitely many dyadic
kernels contribute at this $x$. The pointwise sum is therefore
$T(\sum_{Q\in\mathcal F}b_Q)(x)$ by \eqref{eq:operator} and the partition of
unity. Since the partial sums of $X+Y$ also converge in measure, this
identifies $X+Y$ with that expression almost everywhere on $E^c$.
Chebyshev's inequality and \eqref{eq:cz4} now give
\begin{align}\label{eq:finite}
 \Big|\Big\{x\notin E:
   \big|T\big(\textstyle\sum_{Q\in\mathcal F}b_Q\big)(x)\big|>\lambda/2\Big\}\Big|
 &\leq 4\lambda^{-1}\|X\|_1+16\lambda^{-2}\|Y\|_2^2\notag\\
 &\lesssim_{l,\varepsilon}\lambda^{-1}M_{\mathcal F}
 \lesssim_{l,\varepsilon}\lambda^{-1}\|f\|_1.
\end{align}
The constant is independent of the cardinality of $\mathcal F$.
For a compactly supported dyadic step function we may take
$\mathcal F=\mathcal Q$. Combining \eqref{eq:finite} with \eqref{eq:good}
and the estimate for $|E|$ gives the main estimate \eqref{eq:main}, with
the factor $A\prod_{i=1}^l\|a_i\|_\infty$ restored by homogeneity.

These dyadic step functions are dense in $L^1$ and approximate
$f\in L^1\cap L^2$ in both norms, so the usual weak type density argument
gives the asserted extension.
This proves Theorem~\ref{thm:main} using 
Lemmas~\ref{lem:small}-\ref{lem:dense}.\hfill$\square$

\medskip

\section{Size and translation of the dyadic kernels}\label{sec:ann}
\subsection{Proof of Lemma~\ref{lem:small}}
For $j\in\Z$, the support of $\varphi_j$ lies in
$\{z:2^{j-1}\leq |z|\leq(6/5)2^j\}$. Applying \eqref{eq:size} with
$A\leq1$ gives
\begin{equation}\label{eq:annsize}
 |K_j(z)|\lesssim 2^{-jd}\mathbf1_{\{2^{j-1}\leq|z|\leq2^{j+1}\}}(z),
 \qquad \|K_j\|_1\lesssim 1.
\end{equation}
The segment averages satisfy $|m_{x,y}a_i|\leq1$ under our normalization.
We integrate first in $x$ and obtain
\[
 \|T_jb_Q\|_1\leq
 \int_Q |b_Q(y)|\int_{\R^d}|K_j(x-y)|\,dx\,dy
 =m_Q\|K_j\|_1\lesssim m_Q.
\]
Summing first over $Q\in\mathcal F$ and then over $0\leq n<n_0$ proves
\eqref{eq:small}, because $n_0$ depends only on $d$.

\subsection{A decay bound from the mean zero of a bad function}
In Section~\ref{sec:dense} we will encounter $K_{j(Q,n)}*b_Q$ after fixing
the endpoint of the segment averages. The following translation bound
converts the mean-zero identity for $b_Q$ into decay in $n$.
Write $R=2^j$. For $|v|\leq R/8$ we claim that
\begin{equation}\label{eq:shift}
 \int_{\R^d}|K_j(z-v)-K_j(z)|\,dz\lesssim (|v|/R)^\varepsilon.
\end{equation}
We may take $v\ne0$. If the integrand is nonzero, then $z$ or $z-v$ lies
in the annulus $\{w:R/2\leq |w|\leq2R\}$. The inequality
$\big||z|-|z-v|\big|\leq |v|$ therefore puts $z$ in
$\{z:3R/8\leq |z|\leq17R/8\}$. In particular $2|v|\leq |z|$.
On this larger annulus we write
\begin{align*}
 K_j(z-v)-K_j(z)
 &=\varphi_j(z-v)\big[K(z-v)-K(z)\big] \\
 &\quad+K(z)\big[\varphi_j(z-v)-\varphi_j(z)\big].
\end{align*}
By \eqref{eq:holder}, the first term in absolute value is bounded by a
constant times $R^{-d}(|v|/R)^\varepsilon$. For the second, \eqref{eq:size}
and $\|\nabla\varphi_j\|_\infty\lesssim R^{-1}$ give a bound by a constant
times $R^{-d}|v|/R$. As $0<|v|/R\leq1$ and $0<\varepsilon\leq1$, this term
satisfies the same bound as the first. The larger annulus has volume at
most a constant times $R^d$, so integration gives \eqref{eq:shift}.

For $n\geq n_0$ and $y\in Q$, the scale condition \eqref{eq:scales} gives
\[
 |y-y_Q|\leq \tfrac{\sqrt d}{2}\ell(Q)
           =\tfrac{\sqrt d}{2}2^{-n}R_Q\leq R_Q/8 .
\]
Subtracting the value of the kernel at $x-y_Q$ and using $\int_Q b_Q=0$,
we obtain
\begin{equation}\label{eq:kcancel}
 (K_{j(Q,n)}*b_Q)(x)=
 \int_Q\big[K_{j(Q,n)}(x-y)-K_{j(Q,n)}(x-y_Q)\big]b_Q(y)\,dy.
\end{equation}
We apply \eqref{eq:shift} with $z=x-y_Q$ and $v=y-y_Q$ for each $y\in Q$.
Integration over $Q$ gives
\begin{equation}\label{eq:kcancelbound}
 \|K_{j(Q,n)}*b_Q\|_1\lesssim \int_Q |b_Q(y)|
 \left(\frac{|y-y_Q|}{R_Q}\right)^\varepsilon\,dy
 \lesssim 2^{-n\varepsilon}m_Q .
\end{equation}

\medskip

\section{Sparse cubes and a covering of the dense cubes}\label{sec:geometry}
Fix $n\geq n_0$ and write $j(Q)=j(Q,n)$. Let $d_Q=\ell(D_Q)$ for each
$Q\in\mathcal F$. Recall that
\[
 D_Q=16\cdot 2^n Q,\qquad d_Q=16\cdot 2^n\ell(Q)=16R_Q,
 \qquad \ell(3D_Q)=3d_Q.
\]
If $y\in Q$ and $|x-y|\leq2R_Q$, then
\[
 |x-y_Q|_\infty\leq |x-y|+|y-y_Q|_\infty
 \leq2R_Q+\tfrac12\ell(Q)<8R_Q.
\]
Since $8R_Q=d_Q/2$, both $x$ and $y$ lie in $D_Q$. This applies to every
pair $(x,y)$ contributing to $$T_{j(Q)}b_Q(x)=\int_Q K_{j(Q)}(x-y)
            \left(\prod_{i=1}^l m_{x,y}a_i\right)b_Q(y)\,dy. $$
By \eqref{eq:annsize}, the
normalization $\|a_i\|_\infty\leq1$, and $|D_Q|=16^dR_Q^d$, we obtain
\begin{equation}\label{eq:major}
 |(T_{j(Q)}b_Q)(x)|\lesssim \frac{m_Q}{|D_Q|}\mathbf1_{D_Q}(x).
\end{equation}

\subsection{Proof of Lemma~\ref{lem:sparse}}
Define $H_{\mathrm s}(x)=\sum_{Q\in\mathcal F_s(n)}
(m_Q/|D_Q|)\mathbf1_{D_Q}(x)$. By \eqref{eq:major}, the left side of
\eqref{eq:sparse} is bounded by a constant times $\|H_{\mathrm s}\|_2$.
Expanding the square gives
\[
 \|H_{\mathrm s}\|_2^2
 =\sum_{P,Q\in\mathcal F_s(n)}\frac{m_Pm_Q}{|D_P||D_Q|}\,|D_P\cap D_Q|.
\]
The summand is symmetric in $P,Q$. We therefore bound the sum by twice the
sum over $L(P)\leq L(Q)$, using $|D_P\cap D_Q|\leq |D_P|$ for each
intersecting pair. This explains why \eqref{eq:sparse-def} counts
neighbors of size at most that of $Q$. Enlarging the inner sum to all the
neighbors in \eqref{eq:sparse-def} and using sparsity of $Q$, we obtain
\begin{align*}
 \|H_{\mathrm s}\|_2^2
 &\leq 2\sum_{Q\in\mathcal F_s(n)}\frac{m_Q}{|D_Q|}
       \sum_{\substack{P\in\mathcal F_s(n):\,L(P)\leq L(Q)\\D_P\cap D_Q\ne\varnothing}}m_P \\
 &\leq 2\sum_{Q\in\mathcal F_s(n)}\frac{m_Q}{|D_Q|}\,\delta_n\lambda|D_Q|
 \leq 2\delta_n\lambda M_{\mathcal F}.
\end{align*}
Taking square roots and substituting $\delta_n^{1/2}=(1+n)^{-2}$ gives
\eqref{eq:sparse}.

\subsection{The covering of the dense cubes}\label{sec:cover}
For this fixed $n$, we assign every $Q\in\mathcal F_d(n)$ to exactly one
representative $S\in\mathcal F_d(n)$. The representative is an original
cube. Its closed dilate $3D_S$ determines which cubes it receives, and
$I_S=9D_S$ is a common covering cube for those cubes.

\smallskip
\emph{Ordering and assignment.}
List the dense cubes as $Q_1,\ldots,Q_N$ in nonincreasing order of
$d_Q$, that is $d_{Q_1}\geq\cdots\geq d_{Q_N}$, with $N$ the number of dense cubes. Choose any order
among cubes of equal size and keep it throughout.  Since $n$ is fixed, this orders
both the original cubes and the dilates $3D_Q$ by nonincreasing side length.
If the list is empty there is
nothing to assign. Otherwise repeat the following steps until all cubes
are assigned.
\begin{samepage}
\begin{enumerate}
\item Choose the first unassigned cube $S$ in the list and retain $3D_S$.
\item Assign to $S$ every currently unassigned $Q$ with
      $3D_Q\cap3D_S\ne\varnothing$, including $S$ itself. The dilates are
      closed, so a boundary intersection also counts.
\item Remove the cubes just assigned from the list and repeat until the list is empty.
\end{enumerate}
\end{samepage}
In particular, if $3D_Q$ meets several retained dilates, $Q$ is assigned at
the step when the first of those dilates is retained. An intersection of
two retained dilates is impossible, since the step for the earlier
representative would have removed the later one. The procedure stops
after finitely many steps, with every original cube assigned once.

Let $\mathcal S$ denote the set of representatives and define
\[
 I_S=9D_S,\qquad
 \mathcal Q(I_S)=\{Q\in\mathcal F_d(n): Q\text{ was assigned to }S\}
 \quad(S\in\mathcal S).
\]
We thus have the disjoint partition
$\mathcal F_d(n)=\bigsqcup_{S\in\mathcal S}\mathcal Q(I_S)$.

\smallskip
\emph{Containment in the covering cube.}
Take $Q\in\mathcal Q(I_S)$. The ordering gives $d_Q\leq d_S$, and the
assignment gives a point $w\in3D_Q\cap3D_S$. Consequently
\[
 |y_Q-y_S|_\infty\leq |y_Q-w|_\infty+|w-y_S|_\infty
 \leq \tfrac32(d_Q+d_S).
\]
For every $z\in3D_Q$ we then have
\[
 |z-y_S|_\infty
 \leq |z-y_Q|_\infty+|y_Q-y_S|_\infty
 \leq 3d_Q+\tfrac32d_S\leq \tfrac92 d_S.
\]
The right side is the half side length of $I_S$. This proves
\[
 Q\subset D_Q\subset 3D_Q\subset I_S
 \qquad\text{for every }Q\in\mathcal Q(I_S).
\]

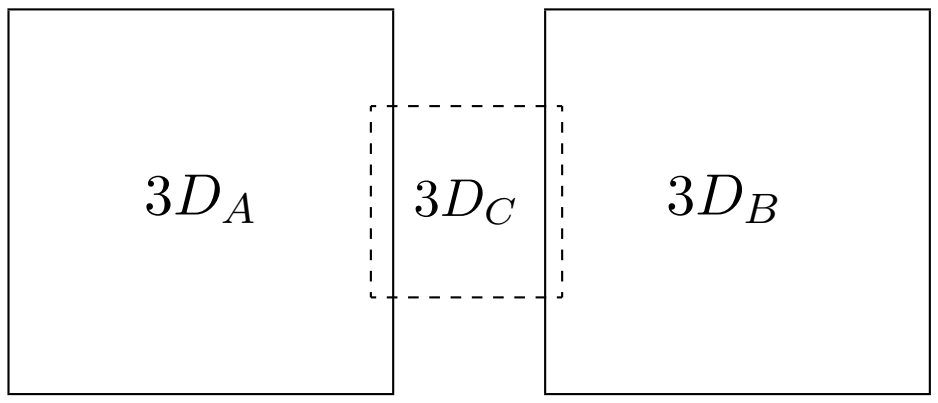
\begin{figure}[htbp]
\centering
\setlength{\unitlength}{1pt}
\begin{picture}(184,78)
\put(2,3){\framebox(72,72){}}
\put(103,3){\framebox(72,72){}}
\put(70,21){\dashbox{2}(36,36){}}
\put(11,1){\makebox(54,77){$3D_A$}}
\put(111,1){\makebox(51,77){$3D_B$}}
\put(70,21){\makebox(36,36){\small $3D_C$}}
\end{picture}
\caption{The dashed dilate $3D_C$ meets both retained dilates. If $3D_A$
is the first retained dilate it meets, $C$ belongs to $\mathcal Q(I_A)$.}\label{fig:assign}
\end{figure}

Figure~\ref{fig:assign} illustrates why the assignment matters. Suppose
$A$ and $B$ are retained in that order, $C$ follows both in the original
list, and $3D_C$ meets both $3D_A$ and $3D_B$. If $3D_A$ is the first
retained dilate that meets $3D_C$, the step for $A$ assigns $C$ to $A$ and
removes it. The intersection with $3D_B$ and the
inequality $d_C\leq d_B$ still give $3D_C\subset I_B$ by the same distance
bound. Thus $3D_C\subset I_A\cap I_B$, and $C$ belongs only to
$\mathcal Q(I_A)$. Its assignment determines where its mass is counted
and which function is used to localize the segment averages.

\smallskip
\emph{The sum of the volumes.}
Define the finite positive measure
\begin{equation}\label{eq:mu}
 \mu(U)=\sum_{P\in\mathcal F}\int_{U\cap P}|b_P(y)|\,dy,
 \qquad U\subset\R^d\ \text{measurable}.
\end{equation}
Its total mass is $\mu(\R^d)=M_{\mathcal F}$. Consider one representative
$S$. Every $P$ counted in the density test at $S$ satisfies $d_P\leq d_S$
and $D_P\cap D_S\ne\varnothing$. The centers therefore satisfy
$|y_P-y_S|_\infty\leq(d_P+d_S)/2$. If $z\in D_P$, then
\[
 |z-y_S|_\infty\leq \tfrac12d_P+\tfrac12(d_P+d_S)\leq\tfrac32 d_S.
\]
Hence $P\subset D_P\subset3D_S$, and the integral defining $\mu(3D_S)$
includes all of $m_P$. For the dense representative $S$, condition
\eqref{eq:sparse-def} fails, so
\begin{equation}\label{eq:lower}
 \mu(3D_S)
 \geq\sum_{\substack{P\in\mathcal F:\ d_P\leq d_S\\D_P\cap D_S\ne\varnothing}}m_P
 >\delta_n\lambda |D_S|.
\end{equation}
The sets $3D_S$ are pairwise disjoint. Summing \eqref{eq:lower} over $S$
and using $|I_S|=9^d|D_S|$ gives
\begin{equation}\label{eq:cover}
 \sum_{S\in\mathcal S}|I_S|=9^d\sum_{S\in\mathcal S}|D_S|
 \leq\frac{9^d}{\delta_n\lambda}\sum_{S\in\mathcal S}\mu(3D_S)
 \leq\frac{9^d}{\delta_n\lambda}M_{\mathcal F}.
\end{equation}
This estimate applies even when the $I_S$ overlap.

\smallskip
\emph{The sum of the assigned masses.}
Put $M_{I_S}=\sum_{Q\in\mathcal Q(I_S)}m_Q$. By the partition,
\begin{equation}\label{eq:assigned}
 \sum_{S\in\mathcal S}M_{I_S}
 =\sum_{S\in\mathcal S}\sum_{Q\in\mathcal Q(I_S)}m_Q
 =\sum_{Q\in\mathcal F_d(n)}m_Q\leq M_{\mathcal F}.
\end{equation}
For the configuration in Figure~\ref{fig:assign}, for instance, $m_C$
contributes to $M_{I_A}$ alone, while its full mass enters both
$\mu(I_A)$ and $\mu(I_B)$.

\smallskip
\emph{Localization of $a_1,\ldots,a_l$.}
Fix $Q\in\mathcal Q(I_S)$, $y\in Q$, and $x$ with
$R_Q/2\leq |x-y|\leq2R_Q$, the annulus in \eqref{eq:annsize} at
$j=j(Q)$. The estimate at the start of Section~\ref{sec:geometry} puts
both endpoints $x,y$ in $D_Q\subset I_S$. By convexity, the point
$y+t(x-y)$ belongs to $I_S$ for every $0\leq t\leq1$. We therefore have
\begin{equation}\label{eq:localize}
 m_{x,y}a_i=\int_0^1 a_i\bigl(y+t(x-y)\bigr)\,dt
          =m_{x,y}(a_i\mathbf1_{I_S}),\qquad 1\leq i\leq l.
\end{equation}
All $Q\in\mathcal Q(I_S)$ can use the same function $a_i\mathbf1_{I_S}$
for each $i$, with a smoothing length chosen separately for each $Q$.

In Section~\ref{sec:smoothing-error}, we apply Lemma~\ref{lem:energy}
once to the whole family $\mathcal Q(I_S)$. The resulting bound has one
mass term involving $M_{I_S}$ and one volume term involving $\lambda|I_S|$.
We use \eqref{eq:assigned} and \eqref{eq:cover}, respectively, to sum
these terms over $S$.

\medskip

\section{A local estimate for segment averages}\label{sec:energy}

Fix a real radial function $\psi\in C_c^\infty(\R^d)$ that equals one on
$\{|\xi|\le1\}$ and vanishes on $\{|\xi|\ge2\}$. For $s>0$ we set
\[
 S_s F=\psi_s^\vee*F,\qquad
 \psi_s^\vee(z)=s^{-d}\psi^\vee(z/s),\qquad
 \widehat{S_s F}(\xi)=\psi(s\xi)\widehat F(\xi).
\]
We will apply the next lemma to all cubes assigned to a single covering
cube $I$. They share a function $F$, while each cube $Q$ has its own smoothing
length $s_Q$. The lemma controls the error $F-S_{s_Q}F$ after taking segment
averages. For each $y\in Q$ we first average the square of the error in the
other endpoint $x$, over the annulus $H_Q(y)$ in the statement. We then
integrate in $y$ against $|b_Q(y)|\,dy$ and sum over $Q$. The normalization
$R_Q^{-d}$ differs from $|H_Q(y)|^{-1}$ by the dimensional factor
$|\{z:1/2\le|z|\le2\}|$.

\begin{lemma}[A local estimate for one bounded function]\label{lem:energy}
Let $I$ be a cube, $c\ge1$, $\lambda>0$, and $F=a\mathbf1_{cI}$ with
$\|a\|_\infty\le1$. Let $\mathcal B(I)$ be a finite family of dyadic cubes in
$I$ with disjoint interiors. For $Q\in\mathcal B(I)$, suppose $b_Q$ is
supported in $Q$ and $m_Q=\|b_Q\|_1\le C_0\lambda |Q|$, where
$C_0=2^{d+1}$ is the dimensional constant in \eqref{eq:cz4}. Put
$m(\mathcal B(I))=\sum_{Q\in\mathcal B(I)}m_Q$. For each positive integer $n$ set
\[
 R_Q=2^{L(Q)+n},\quad s_Q=2^{-n/2}R_Q,\quad
 h_n=(1+n)^{-24},\quad t_n=(1+n)^{-3},
\]
and put $H_Q(y)=\{x:R_Q/2\le |x-y|\le 2R_Q\}$. There is an exponent
$\kappa=\kappa(d)>0$ such that for every $n\geq n_0$ as in \eqref{eq:scales}, we have
\begin{equation}\label{eq:energy-local}
\begin{aligned}
 &\sum_{Q\in\mathcal B(I)}\int_Q |b_Q(y)|R_Q^{-d}
       \int_{H_Q(y)}|m_{x,y}(F-S_{s_Q}F)|^2\,dx\,dy\\
 &\hspace{35mm}\lesssim_c (t_n^2+h_n^{-\kappa}2^{-n})m(\mathcal B(I))
                    +h_n^{1/2}\lambda |I|.
\end{aligned}
\end{equation}
\end{lemma}

\begin{proof}
Fix $n\ge n_0$ and write $u_Q=F-S_{s_Q}F$ for $Q\in\mathcal B(I)$.
We first make a microlocal decomposition by partitioning the segment directions.
Let $\Theta_n$ be a maximal subset of the unit sphere $S^{d-1}$ whose points
have mutual Euclidean distances at least $h_n$. By maximality, the closed
spherical caps of Euclidean radius $h_n$ centered at these points cover the
sphere. Fix an order on the caps and assign each direction to the first cap
containing it. The resulting measurable cells $\Omega_\nu$, $\nu\in\Theta_n$,
partition the sphere and satisfy $|\theta-\nu|\le h_n$ for
$\theta\in\Omega_\nu$. The caps of radius $h_n/3$ are disjoint and each has measure comparable to $h_n^{d-1}$, whence
$\#\Theta_n\lesssim h_n^{-(d-1)}$.

For each cell we separate the frequencies according to their angle with
its center $\nu$. Choose a smooth even function $0\le\beta\le1$ equal to
one on $[-3,3]$ and supported in $[-5,5]$. For $\nu\in\Theta_n$ define the
symbol $g_\nu$ and the multiplier $G_\nu$ on $L^2$ by
\[
 g_\nu(\xi)=\beta\!\left(\frac{\nu\cdot\xi}{h_n|\xi|}\right)
 \quad(\xi\ne0),\qquad
 \widehat{G_\nu w}(\xi)=g_\nu(\xi)\widehat w(\xi),\qquad w\in L^2.
\]
Fix $Q\in\mathcal B(I)$, $y\in Q$, and $x\in H_Q(y)$. Set $v=x-y$,
$\theta=v/|v|$, and $z_t=y+tv$, and take the unique $\nu$ for which
$\theta\in\Omega_\nu$. We split the segment average at $t_n$ and apply the
frequency cutoffs on the remaining interval. This gives
$m_{x,y}u_Q=A_1+A_2+A_3$, where $\mathrm{Id}$ denotes the identity and
\[
 A_1=\int_0^{t_n}u_Q(z_t)\,dt,\qquad
 A_2=\int_{t_n}^1(\mathrm{Id}-G_\nu)u_Q(z_t)\,dt,\qquad
 A_3=\int_{t_n}^1G_\nu u_Q(z_t)\,dt .
\]
We use $|A_1+A_2+A_3|^2\le3\sum_{i=1}^3|A_i|^2$. The length of the
initial interval controls $A_1$. For $A_2$ we use oscillation along each
segment, and for $A_3$ we count the directions that contribute at a fixed
frequency.

\smallskip
\textit{Estimate of $A_1$.}
Young's inequality gives $\|u_Q\|_\infty\le 1+\|\psi^\vee\|_1$.
Thus $|A_1|\lesssim t_n$ almost everywhere. Since
$R_Q^{-d}|H_Q(y)|=|\{w:1/2\le|w|\le2\}|$, the first contribution
to \eqref{eq:energy-local} is bounded by a constant times $t_n^2 m(\mathcal B(I))$.

\smallskip
\textit{Estimate of $A_2$.}
Fix a displacement $v$ in the annulus $R_Q/2\le|v|\le2R_Q$, so that
$\theta$ and $\nu$ are fixed as $y$ varies. On $\supp(1-g_\nu)$ away from
the origin we have
\[
 |\theta\cdot\xi|
 \ge |\nu\cdot\xi|-|\theta-\nu||\xi|\ge 2h_n|\xi|.
\]
For $s>0$ define
\[
 p_{\theta,\nu,s}(\xi)=
 \frac{(1-g_\nu(\xi))(1-\psi(s\xi))}{i\theta\cdot\xi},
 \qquad V_{\theta,\nu,s}=p_{\theta,\nu,s}^\vee*F .
\]
The numerator vanishes near the origin by the support of $1-\psi(s\xi)$,
and near every other point of the hyperplane $\theta\cdot\xi=0$ by the
preceding inequality. We extend the quotient by zero there. We will use
the bound, uniform in $\theta\in\Omega_\nu$ and $s>0$,
\[
 \|p_{\theta,\nu,s}^\vee\|_1\lesssim h_n^{-\kappa_0}s
 \qquad\text{for some }\kappa_0=\kappa_0(d).
\]
To verify the claim choose a cutoff $\chi\in C_c^\infty(\R^d)$ supported in
$\{\eta:1/2\le|\eta|\le2\}$ with $\sum_{k\in\Z}\chi(2^{-k}\xi)=1$ for
$\xi\ne0$. Write $L=2^k$, $p=p_{\theta,\nu,s}$, and
\[
 P_L(\eta)=\chi(\eta)p(L\eta)
 =\frac{\chi(\eta)(1-g_\nu(\eta))(1-\psi(sL\eta))}
        {iL\theta\cdot\eta}.
\]
We have $P_L=0$ for $2sL\le1$. On $1/2\le|\eta|\le2$, the chain rule
and homogeneity give, for every multi-index $\gamma$,
\[
 |\partial^\gamma g_\nu(\eta)|\lesssim_\gamma h_n^{-|\gamma|},\qquad
 |\partial^\gamma (\theta\cdot\eta)^{-1}|
    \lesssim_\gamma h_n^{-1-|\gamma|}
       \quad\text{on }\supp(1-g_\nu).
\]
Indeed $|\theta\cdot\eta|\ge h_n$ on this support. For $|\gamma|>0$,
$\partial^\gamma[\psi(sL\eta)]=(sL)^{|\gamma|}
(\partial^\gamma\psi)(sL\eta)$ can be nonzero only if $1/2\le sL\le4$.
It follows from the product rule that
\[
 \|\partial^\gamma P_L\|_\infty\lesssim_\gamma L^{-1}h_n^{-1-|\gamma|}.
\]
Take the smallest integer $N>d/2$. Integration by parts with the Laplacian $\Delta_\eta$ in the $\eta$ variable gives
\[
 (1+|z|^2)^N P_L^\vee(z)
  =(2\pi)^{-d}\int e^{iz\cdot\eta}(1-\Delta_\eta)^N P_L(\eta)\,d\eta,
\]
so that
\[
 \|P_L^\vee\|_1
  \lesssim_Nh_n^{-(2N+1)}L^{-1}\int_{\R^d}(1+|z|^2)^{-N}\,dz .
\]
The inverse transform of $\chi(\cdot/L)p$ is $L^d P_L^\vee(L\cdot)$,
with the same $L^1$ norm. Summing these kernels in $L^1$ therefore gives
\[
 \|p^\vee\|_1\lesssim h_n^{-(2N+1)}
          \sum_{2^k>1/(2s)}2^{-k}\lesssim h_n^{-(2N+1)}s.
\]
This proves the claim with $\kappa_0=2N+1$ and gives
$\|V_{\theta,\nu,s}\|_\infty\lesssim h_n^{-\kappa_0}s$.

We now evaluate the segment integral at the fixed displacement $v$.
Write $A_2(y,v)$ for the defining integral with $x=y+v$, extended to
$y\in\R^d$, and let $\mathcal F_y$ denote the Fourier transform in $y$.
For $w\in L^2$, the translation formula is
\[
 w(\,\cdot+tv)=\mathcal F_y^{-1}\!\left[e^{itv\cdot\xi}\widehat w(\xi)\right]
 \quad\text{in }L^2(\R^d).
\]
Apply it to
$w=(\mathrm{Id}-G_\nu)u_Q\in L^2$. Since the translations are continuous
in $t$ in $L^2$, the Fourier transform commutes with the integral over
$[t_n,1]$. With $V=V_{\theta,\nu,s_Q}$ we obtain
\begin{align*}
 \mathcal F_y[A_2(\cdot,v)](\xi)
 &= (1-g_\nu(\xi))(1-\psi(s_Q\xi))\widehat F(\xi)
                  \int_{t_n}^1 e^{itv\cdot\xi}\,dt\\
 &= |v|^{-1}\big(e^{iv\cdot\xi}-e^{it_n v\cdot\xi}\big)\widehat V(\xi).
\end{align*}
Indeed, on the support of the first multiplier the denominator
$i v\cdot\xi=i|v|\theta\cdot\xi$ is nonzero. The integration in $t$
therefore produces the difference of the two exponential factors, and
$\widehat V=p_{\theta,\nu,s_Q}\widehat F$. Inverting in $y$ gives, for
almost every $y$,
\[
 A_2(y,v)=\frac{V(y+v)-V(y+t_n v)}{|v|},\qquad
 |A_2(y,v)|\le\frac{2\|V\|_\infty}{|v|}
 \lesssim h_n^{-\kappa_0}\frac{s_Q}{R_Q}=h_n^{-\kappa_0}2^{-n/2}.
\]
The bound is uniform in $v$. The finite measurable cell partition and
the defining integral give joint measurability in $(y,v)$. We can thus
apply Fubini's theorem and change variables to $x=y+v$ to obtain the bound
for almost every $(x,y)$ in the annular integral. Squaring and integrating
gives a contribution $\lesssim h_n^{-2\kappa_0}2^{-n}m(\mathcal B(I))$
to \eqref{eq:energy-local}.

\smallskip
\textit{Estimate of $A_3$.}
In this case the frequency support satisfies $|\nu\cdot\xi|\le5h_n|\xi|$.
We first separate the dependence on the cubes from the dependence on $F$.
This produces weights whose norms we can estimate using the disjoint
cubes, and a square function we can estimate by counting the directions
that meet a given frequency.

\smallskip
\textit{Reduction to rectangles.}
Let $M$ be the centered Hardy-Littlewood maximal operator over balls, so that
$Mw(u)=\sup_{r>0}|B(u,r)|^{-1}\int_{B(u,r)}|w(z)|\,dz$, where
$B(u,r)=\{z:|z-u|<r\}$. The kernel satisfies
$|\psi_s^\vee(z)|\lesssim s^{-d}(1+|z|/s)^{-d-1}$. On $|z|\le s$
we use $\lesssim s^{-d}$, and on $2^{k-1}s<|z|\le2^ks$, $k\ge1$,
we use $\lesssim 2^{-k(d+1)}s^{-d}$. Enlarging each region of integration
to the ball of radius $2^ks$ gives
\begin{align*}
 |S_sw(u)|&\lesssim\sum_{k\ge0}2^{-k(d+1)}s^{-d}
               \int_{|z|\le 2^ks}|w(u-z)|\,dz\\
 &\lesssim\sum_{k\ge0}2^{-k}Mw(u)\lesssim Mw(u).
\end{align*}
Choose $C_*$ so that $|S_sw|\le C_*Mw$ for every $s>0$. Since $G_\nu$
commutes with $S_s$, the function
\[
 U_\nu=|G_\nu F|+C_*M(G_\nu F)
\]
dominates $|G_\nu u_Q|$ for every $Q\in\mathcal B(I)$. By the
Cauchy-Schwarz inequality in $t$,
\[
 |A_3|^2\le\int_{t_n}^1 U_\nu(y+t(x-y))^2\,dt .
\]

Fix $t\in[t_n,1]$. Choose an orthonormal frame $e_1=\nu,e_2,\ldots,e_d$ and set
\[
 B_{\nu,h_n}=\{z:|z\cdot\nu|\le1/2,\ |z\cdot e_k|\le h_n/2\ (2\le k\le d)\},
 \qquad J_{Q,\nu,t}=y_Q+10tR_QB_{\nu,h_n}.
\]
The rectangle $J_{Q,\nu,t}$ has volume $10^dh_n^{d-1}(tR_Q)^d$.
For any $y\in Q$, the half diagonal of $Q$ and \eqref{eq:scales} give
\[
 |y-y_Q|\le\frac{\sqrt d}{2}2^{-n}R_Q\le\frac{h_ntR_Q}{2}.
\]
This proves $Q\subset J_{Q,\nu,t}$. Now fix such a $y$ and take
$x\in H_Q(y)$ with $\theta\in\Omega_\nu$. Since
$z_t-y_Q=(y-y_Q)+t|v|\theta$ and $e_k\perp\nu$ for $k\ge2$, we have
\begin{align*}
 |(z_t-y_Q)\cdot\nu|&\le h_n tR_Q/2+2tR_Q<5tR_Q,\\
 |(z_t-y_Q)\cdot e_k|&\le h_n tR_Q/2+2tR_Q|\theta-\nu|
 \le (5/2)h_n tR_Q\qquad(2\le k\le d).
\end{align*}
These bounds place $z_t$ in $J_{Q,\nu,t}$ for all such $x$.
The change of variables $z=y+t(x-y)$ has Jacobian $t^d$ and gives
\[
 R_Q^{-d}\int_{\substack{x\in H_Q(y)\\(x-y)/|x-y|\in \Omega_\nu}}
       U_\nu(y+t(x-y))^2\,dx
 \le \frac{10^dh_n^{d-1}}{|J_{Q,\nu,t}|}\int_{J_{Q,\nu,t}}U_\nu(z)^2\,dz .
\]
Integration against $|b_Q(y)|\,dy$ supplies $m_Q$. After summing in
$Q$ and $\nu$, it therefore suffices to estimate
\begin{equation}\label{eq:energy-wu}
 \int_{t_n}^1\!\int_{\R^d}\sum_{\nu\in\Theta_n} W_{\nu,t}U_\nu^2\,dz\,dt,
 \qquad W_{\nu,t}=h_n^{d-1}\sum_{Q\in\mathcal B(I)}
                 \frac{m_Q}{|J_{Q,\nu,t}|}\mathbf1_{J_{Q,\nu,t}} .
\end{equation}

\smallskip
\textit{Bounds for the weights.}
For $2<q<\infty$ put $q'=q/(q-1)$. To estimate the weights in $L^q$ we use
averages over translates and dilates of the single rectangle $B_{\nu,h_n}$.
The associated maximal operator is
\[
 M_{\nu,h_n}w(z)=\sup_{\substack{a\in\R^d,\ r>0\\z\in a+rB_{\nu,h_n}}}
       \frac{1}{|rB_{\nu,h_n}|}\int_{a+rB_{\nu,h_n}}|w(u)|\,du .
\]
Let $L_{\nu,h_n}$ send the standard coordinate vectors to
$\nu,h_n e_2,\ldots,h_n e_d$, and let $M_{\rm cub}$ be the uncentered cube maximal
operator. A change of variables in the averages gives
$(M_{\nu,h_n}w)\circ L_{\nu,h_n}=M_{\rm cub}(w\circ L_{\nu,h_n})$. The
$L^p$ boundedness of $M_{\rm cub}$ for $1<p\le\infty$ \cite[Chapter I]{Stein}
therefore gives
\begin{align*}
 \|M_{\nu,h_n}w\|_{q'}
  &= |\det L_{\nu,h_n}|^{1/q'}
     \|M_{\rm cub}(w\circ L_{\nu,h_n})\|_{q'}\\
  &\le C_{d,q}|\det L_{\nu,h_n}|^{1/q'}\|w\circ L_{\nu,h_n}\|_{q'}
   = C_{d,q}\|w\|_{q'},
\end{align*}
since $\|w\circ L_{\nu,h_n}\|_{q'}=|\det L_{\nu,h_n}|^{-1/q'}\|w\|_{q'}$.
This is uniform in $\nu$ and $h_n$.
Since the average of $|w|$ on $J_{Q,\nu,t}$ is at most $M_{\nu,h_n}w(z)$
at each $z\in Q$, we have
\begin{align*}
 \int W_{\nu,t}(u)|w(u)|\,du
 &=h_n^{d-1}\sum_{Q\in\mathcal B(I)}
       \frac{m_Q}{|J_{Q,\nu,t}|}\int_{J_{Q,\nu,t}}|w(u)|\,du\\
 &\le h_n^{d-1}\sum_{Q\in\mathcal B(I)}
          \frac{m_Q}{|Q|}\int_Q M_{\nu,h_n}w(z)\,dz
 \le C_0 h_n^{d-1}\lambda\int_I M_{\nu,h_n}w(z)\,dz .
\end{align*}
The last inequality follows from $m_Q\le C_0\lambda|Q|$ and disjointness.
Applying H\"older's inequality on $I$, then duality in $w$, gives
$\|W_{\nu,t}\|_q\lesssim_{d,q} C_0h_n^{d-1}\lambda |I|^{1/q}$. Thus
\begin{equation}\label{eq:energy-weights}
 \|\max_\nu W_{\nu,t}\|_q
 \le\Big(\sum_\nu\|W_{\nu,t}\|_q^q\Big)^{1/q}
 \lesssim_{d,q} C_0h_n^{d-1-(d-1)/q}\lambda |I|^{1/q}.
\end{equation}

\smallskip
\textit{Summation in the angular variable.}
Fix $\xi\ne0$ and let $\omega=\xi/|\xi|$. If $g_\nu(\xi)\ne0$, then
$|\nu\cdot\omega|\le5h_n$. The radius-$h_n/3$ caps about these centers lie
in the strip $|\theta\cdot\omega|\le6h_n$. Write
$\theta=r\omega+\sqrt{1-r^2}\,\eta$, where $r=\theta\cdot\omega$ and $\eta$
is a unit vector in $\omega^\perp$. At height $r$ the cross section has
radius $\sqrt{1-r^2}$, and the surface measure element in $r$ contributes
the additional factor $(1-r^2)^{-1/2}$. Thus the strip has surface measure
\[
 \sigma_{d-2}\int_{-6h_n}^{6h_n}(1-r^2)^{(d-3)/2}\,dr\lesssim_d h_n
 \qquad(6h_n\le1/2),
\]
where $\sigma_{d-2}$ is the surface measure of $S^{d-2}$. In $d=2$,
the two possible values of $\eta$ give the two short arcs and $\sigma_0=2$.
Each cap has measure comparable to $h_n^{d-1}$, and the
caps are disjoint. Since $|g_\nu|\le1$, this proves
$\sum_\nu |g_\nu(\xi)|^2\lesssim h_n^{-(d-2)}$.
Set $\Psi=(\sum_\nu U_\nu^2)^{1/2}$. The $L^2$ boundedness of the
Hardy-Littlewood maximal operator and Plancherel's theorem give
\begin{equation}\label{eq:energy-h2}
 \|\Psi\|_2^2\lesssim\sum_\nu\|G_\nu F\|_2^2
 =(2\pi)^{-d}\int\sum_\nu |g_\nu(\xi)|^2|\widehat F(\xi)|^2\,d\xi
 \lesssim_c h_n^{-(d-2)}|I|.
\end{equation}
To estimate $\Psi$ in $L^{2q'}$ by interpolation, we also need
an $L^4$ estimate. Since $|\xi|^{|\gamma|}|\partial^\gamma g_\nu(\xi)|
\lesssim_\gamma h_n^{-|\gamma|}$ for $|\gamma|\le d+2$, the Mihlin multiplier theorem
and the $L^p$ boundedness of the Hardy-Littlewood maximal operator for
$1<p\le\infty$ \cite[Chapters I and IV]{Stein} give
$\|U_\nu\|_4\lesssim h_n^{-(d+2)}\|F\|_4$. The triangle inequality gives
\begin{equation}\label{eq:energy-h4}
 \|\Psi\|_4^2=\Big\|\sum_\nu U_\nu^2\Big\|_2
 \le\sum_\nu\|U_\nu\|_4^2\lesssim_c h_n^{-2\kappa_1}|I|^{1/2},
 \qquad \kappa_1=d+2+(d-1)/2.
\end{equation}
The last inequality follows from $\#\Theta_n\lesssim h_n^{-(d-1)}$ and
$\|F\|_4^2\le|cI|^{1/2}$. Since $1<q'<2$, we interpolate between
\eqref{eq:energy-h2} and \eqref{eq:energy-h4} at $2q'$. With
$\alpha=2/q$ we have $1/(2q')=(1-\alpha)/2+\alpha/4$, whence
\[
 \|\Psi^2\|_{q'}\le(\|\Psi\|_2^2)^{1-\alpha}(\|\Psi\|_4^2)^\alpha
 \lesssim_c h_n^{-(d-2)(1-2/q)-4\kappa_1/q}|I|^{1/q'} .
\]
Apply H\"older's inequality in $z$ and insert \eqref{eq:energy-weights}.
We obtain, uniformly in $t\in[t_n,1]$,
\[
 \int_{\R^d}\sum_\nu W_{\nu,t}U_\nu^2\,dz
 \le\|\max_\nu W_{\nu,t}\|_q\|\Psi^2\|_{q'}
 \lesssim_{c,q}h_n^{1-(5d+9)/q}\lambda |I|.
\]
In the exponent, $h_n^{d-1}$ from the rectangle weights combines with
$h_n^{-(d-2)}$ from the $L^2$ count of directions. The loss is
$[(d-1)-2(d-2)+4\kappa_1]/q=(5d+9)/q$. Taking $q=2(5d+9)$ and integrating
in $t$ bounds \eqref{eq:energy-wu} by a constant times
$h_n^{1/2}\lambda|I|$. Together with the bounds for $A_1$ and $A_2$,
this proves \eqref{eq:energy-local} with $\kappa=2\kappa_0$.
\end{proof}

\medskip

\section{The contribution of the dense cubes}\label{sec:dense}

Fix an integer $n\geq n_0$. To prove Lemma~\ref{lem:dense}, we will first
smooth the segment averages on each group of dense cubes. We then move
the endpoint $y$ to $y_Q$ in those averages and apply the cancellation
of $b_Q$ in the remaining convolution.

Recall from Section~\ref{sec:cover} that
$I_S=9D_S$ for each representative $S\in\mathcal S$ and that
\[
 \mathcal Q(I_S)=\{Q\in\mathcal F_d(n):Q\text{ was assigned to }S\}.
\]
These families partition $\mathcal F_d(n)$. For $Q\in\mathcal Q(I_S)$ we
have $Q\subset D_Q\subset I_S$. Suppose $y\in Q$ and
$x\in H_Q(y)=\{x:R_Q/2\leq |x-y|\leq 2R_Q\}$. Then
$|x-y_Q|_\infty\leq 2R_Q+2^{L(Q)}/2<8R_Q$, the half side length of $D_Q$.
Thus $x,y\in D_Q$ and, by convexity, $y+t(x-y)\in I_S$ for $0\leq t\leq1$.
These are precisely the hypotheses in \eqref{eq:localize}. In particular,
whenever $y\in Q$ and $K_{j(Q,n)}(x-y)\ne0$, we may replace $a_i$ in the
segment average by $F_{i,I_S}=a_i\mathbf1_{I_S}$ for every $1\leq i\leq l$.

All cubes assigned to $S$ use the same input $F_{i,I_S}$. For each $Q$ in
that group the smoothing length $s_Q=2^{-n/2}R_Q$ is the geometric mean
of $\ell(Q)$ and $R_Q$. Define
\[
 a_{i,Q}=S_{s_Q}F_{i,I_S},\qquad
 u_{i,Q}=F_{i,I_S}-a_{i,Q}.
\]
We write the annular integral with the functions $a_{i,Q}$ in the form
\[
 T^{\rm sm}_{j(Q,n)}b_Q(x)
 =\int_Q K_{j(Q,n)}(x-y)
       \left(\prod_{i=1}^l m_{x,y}a_{i,Q}\right)b_Q(y)\,dy .
\]
The smoothed integral is attached to $Q$. Its functions $a_{i,Q}$
are determined by $s_Q$ and the representative of $Q$.

\subsection{Smoothing \texorpdfstring{$a_i$}{each bounded function} one at a time}\label{sec:smoothing-error}
For each dense cube $Q$ we introduce the measure
\[
 d\rho_Q(x,y)=|b_Q(y)|\mathbf1_Q(y)R_Q^{-d}
              \mathbf1_{H_Q(y)}(x)\,dx\,dy.
\]
The substitution $x=y+R_Q z$ gives
$\int d\rho_Q=|\{z:1/2\leq|z|\leq2\}|\,m_Q$.
For $1\leq i\leq l$, let
\[
 E_i=\sum_{S\in\mathcal S}\ \sum_{Q\in\mathcal Q(I_S)}
                    \int |m_{x,y}u_{i,Q}|^2\,d\rho_Q(x,y).
\]
Fix $S\in\mathcal S$. The cubes in $\mathcal Q(I_S)$ lie in $I_S$ and have disjoint
interiors. By \eqref{eq:cz4}, each satisfies $m_Q\leq C_0\lambda|Q|$ with $C_0=2^{d+1}$.
We apply Lemma~\ref{lem:energy} to the entire family $\mathcal Q(I_S)$
with $I=I_S$, $c=1$, $\mathcal B(I_S)=\mathcal Q(I_S)$ and $F=F_{i,I_S}$. Since
$\sum_{Q\in\mathcal B(I_S)}m_Q=M_{I_S}$, Lemma~\ref{lem:energy} gives
\[
 \sum_{Q\in\mathcal Q(I_S)}\int |m_{x,y}u_{i,Q}|^2\,d\rho_Q(x,y)
 \lesssim (t_n^2+h_n^{-\kappa}2^{-n})M_{I_S}+h_n^{1/2}\lambda|I_S|.
\]
The volume cost $\lambda|I_S|$ appears once for the whole group. Summing
over $S$, we apply the assigned-mass identity \eqref{eq:assigned} to the
first term and the covering-volume bound \eqref{eq:cover} to the second.
This gives
\begin{align}
 E_i
 &\lesssim (t_n^2+h_n^{-\kappa}2^{-n})\sum_{S\in\mathcal S}M_{I_S}
           +h_n^{1/2}\lambda\sum_{S\in\mathcal S}|I_S|\notag\\
 &\lesssim\big(t_n^2+h_n^{-\kappa}2^{-n}+h_n^{1/2}\delta_n^{-1}\big)M_{\mathcal F}.
 \label{eq:Ei}
\end{align}
In particular,
$E_i^{1/2}\lesssim e_n M_{\mathcal F}^{1/2}$, where
\begin{equation}\label{eq:en}
 e_n=t_n+h_n^{-\kappa/2}2^{-n/2}+h_n^{1/4}\delta_n^{-1/2}.
\end{equation}

To apply this estimate to the product of the $l$ segment averages, fix
$Q\in\mathcal Q(I_S)$ and a pair $(x,y)$ in the support of $\rho_Q$.
Replace the factors in increasing order of their index. Subtracting the
products before and after the $i$th replacement, we obtain
\begin{align}
 &\prod_{i=1}^{l}m_{x,y}F_{i,I_S}-\prod_{i=1}^{l}m_{x,y}a_{i,Q} \notag\\
 &\hspace{0.6cm}=
 \sum_{i=1}^{l}\left(\prod_{k<i}m_{x,y}a_{k,Q}\right)
       (m_{x,y}u_{i,Q})\left(\prod_{k>i}m_{x,y}F_{k,I_S}\right).
 \label{eq:product}
\end{align}
Here and below an empty product equals one. The factors other than
$m_{x,y}u_{i,Q}$ are bounded by $\max(1,\|\psi^\vee\|_1)$, by Young's
inequality for the smoothed factors. Since
$|K_{j(Q,n)}(x-y)|\lesssim R_Q^{-d}\mathbf1_{H_Q(y)}(x)$, integrating
\eqref{eq:product} against the kernel and $|b_Q(y)|$ gives the first
inequality below. For the second, apply the Cauchy-Schwarz inequality
with respect to $\rho_Q$ and then in the sum over $Q$.
\begin{align}
 \sum_{Q\in\mathcal F_d(n)}
  \|T_{j(Q,n)}b_Q-T^{\rm sm}_{j(Q,n)}b_Q\|_1
 &\lesssim_l\sum_{i=1}^l\sum_{Q\in\mathcal F_d(n)}
                          \int |m_{x,y}u_{i,Q}|\,d\rho_Q \notag\\
 &\lesssim_l\sum_{i=1}^l
      \left(\sum_{Q\in\mathcal F_d(n)}\int d\rho_Q\right)^{1/2}E_i^{1/2}
 \notag\\
 &\lesssim_l e_n M_{\mathcal F}.\label{eq:smerror}
\end{align}

\subsection{Fixing the common endpoint}
We now use the choice of $s_Q$ to move the endpoint $y$ of each smoothed
average to the center $y_Q$. Differentiating the convolution gives
\[
 \|a_{i,Q}\|_\infty\leq\|\psi^\vee\|_1,\qquad
 \|\nabla a_{i,Q}\|_\infty\leq s_Q^{-1}\|\nabla\psi^\vee\|_1.
\]
At parameter $t$, the points on the two segments ending at $x$ are
$(1-t)|y-y_Q|$ apart. Consequently, for $y\in Q$,
\[
 |m_{x,y}a_{i,Q}-m_{x,y_Q}a_{i,Q}|
 \leq \|\nabla a_{i,Q}\|_\infty |y-y_Q|\int_0^1(1-t)\,dt
 \lesssim\frac{2^{L(Q)}}{s_Q}=2^{-n/2}.
\]
Let $v_Q(x)=\prod_{i=1}^l m_{x,y_Q}a_{i,Q}$. Applying the product identity
\eqref{eq:product} to the averages with endpoints $y$ and $y_Q$, we obtain
\[
 \left|\prod_{i=1}^l m_{x,y}a_{i,Q}-v_Q(x)\right|
 \lesssim_l2^{-n/2}.
\]
In $T^{\rm sm}_{j(Q,n)}b_Q(x)$ we now replace $\prod_{i=1}^l m_{x,y}a_{i,Q}$
by $v_Q(x)$. The latter is independent of $y$, so the modified integral equals
\[
 \int_Q K_{j(Q,n)}(x-y)v_Q(x)b_Q(y)\,dy
   =v_Q(x)(K_{j(Q,n)}*b_Q)(x).
\]
By \eqref{eq:annsize} the difference satisfies
\begin{align*}
 \|T^{\rm sm}_{j(Q,n)}b_Q-v_Q(K_{j(Q,n)}*b_Q)\|_1
 &\lesssim_l2^{-n/2}\int_Q |b_Q(y)|
                    \int_{\R^d}|K_{j(Q,n)}(x-y)|\,dx\,dy\\
 &\lesssim_l2^{-n/2}m_Q .
\end{align*}

We can now use $\int_Q b_Q=0$ in the remaining convolution.
By \eqref{eq:kcancelbound} and $\|v_Q\|_\infty\leq\|\psi^\vee\|_1^l$,
\[
 \|v_Q(K_{j(Q,n)}*b_Q)\|_1\lesssim_l2^{-n\varepsilon}m_Q .
\]

Finally, we sum over $Q\in\mathcal F_d(n)$. By the triangle inequality,
\eqref{eq:smerror}, and the preceding two bounds,
\begin{align*}
 \sum_Q\|T_{j(Q,n)}b_Q\|_1
 &\leq \sum_Q\|T_{j(Q,n)}b_Q-T^{\rm sm}_{j(Q,n)}b_Q\|_1\\
 &\quad+\sum_Q\|T^{\rm sm}_{j(Q,n)}b_Q-v_Q(K_{j(Q,n)}*b_Q)\|_1
       +\sum_Q\|v_Q(K_{j(Q,n)}*b_Q)\|_1\\
 &\lesssim_l e_n M_{\mathcal F}
         +(2^{-n/2}+2^{-n\varepsilon})\sum_Qm_Q\\
 &\lesssim_l(e_n+2^{-n/2}+2^{-n\varepsilon})M_{\mathcal F},
\end{align*}
where the last inequality follows from \eqref{eq:assigned}. Put
$\gamma_{n,\varepsilon}=e_n+2^{-n/2}+2^{-n\varepsilon}$.
By \eqref{eq:scales} and $\delta_n=(1+n)^{-4}$, formula \eqref{eq:en} gives
$e_n=(1+n)^{-3}+(1+n)^{12\kappa}2^{-n/2}+(1+n)^{-4}$. These three
terms are summable, the middle one by the ratio test. For each $\varepsilon>0$,
\[
 \sum_{n\geq n_0}\gamma_{n,\varepsilon}
 =\sum_{n\geq n_0} e_n+
    \frac{2^{-n_0/2}}{1-2^{-1/2}}+
    \frac{2^{-n_0\varepsilon}}{1-2^{-\varepsilon}}<\infty .
\]
This proves both assertions of \eqref{eq:dense} and completes the proof of
Lemma~\ref{lem:dense}.

\medskip

\section*{Acknowledgement}
During the preparation of the manuscript,
the authors used ChatGPT for assistance. The author takes responsibility for the mathematical arguments and the final content of the paper.
%\subsection*{Acknowledgement} The author would like to thank the referees for their very careful reading and valuable suggestions.
%\clearpage

\end{document}